\documentclass[11pt,twoside,a4paper]{article}

\usepackage{amssymb}
\usepackage{amsmath}
\usepackage{amsthm}
\usepackage{color}
\usepackage{mathrsfs}
\usepackage{indentfirst}
\usepackage{txfonts}

\allowdisplaybreaks[1]
\ifdefined\pdfpagewidth
  \pdfpagewidth=\paperwidth
  \pdfpageheight=\paperheight
\fi
\newtheorem{theorem}{Theorem}[section]
\newtheorem{lemma}[theorem]{Lemma}
\newtheorem{corollary}[theorem]{Corollary}
\newtheorem{proposition}[theorem]{Proposition}
\theoremstyle{definition}
\newtheorem{remark}[theorem]{Remark}

\numberwithin{equation}{section}

\newcommand{\R}{\mathbb R}
\newcommand{\Bbar}{\overline B}
\newcommand{\Lip}{\operatorname{Lip}}
\newcommand{\capa}{\operatorname{cap}}
\newcommand{\supp}{\operatorname{supp}}
\newcommand{\en}{\mathcal E}
\newcommand{\har}{\mathcal H}
\newcommand{\dd}{\,d}
\newcommand{\ds}{\dd\sigma}
\newcommand{\dx}{\dd x}
\newcommand{\al}{\alpha}
\newcommand{\la}{\lambda}
\newcommand{\tht}{\theta}
\newcommand{\ind}{\mathbf{1}}
\newcommand{\inner}[2]{\langle #1,#2\rangle}
\newcommand{\av}[1]{\frac{1}{A}\int_S #1\ds}

\begin{document}

\arraycolsep=1pt

\title{\bf\Large Sharp Capacitary Trace Inequality on the Unit Ball
\footnotetext{\hspace{-0.35cm} 2020 {\it Mathematics Subject Classification}.
Primary 46E35, 35P15. Secondary 31B15, 49R05.
\endgraf {\it Key words and phrases.}
Wiener capacity, trace inequality, mixed Steklov eigenvalue,
spherical rearrangement, Poisson semigroup.
}}
\author{Hongchao Jia and Xianjie Yan\footnote{Corresponding author, E-mail:
\texttt{xianjieyan@henu.edu.cn}/{\color{red}{December 25, 2026}}/Final version.}}
\date{}
\maketitle

\vspace{-0.7cm}

\begin{center}
\begin{minipage}{15cm}
{\bf Abstract}\quad
Let $n\geq3$, $B$ be the unit ball in $\R^n$, and $S:=\partial B$.
For any closed set $F\subset\Bbar$, let $\capa(F)$ denote its Wiener capacity.
Let $\la_F$ denote the first mixed Steklov eigenvalue with Dirichlet
condition on $F$.
In this article, the authors establish the inequality
$\la_F\geq\la_{K_\tht}$ for any closed set $F\subset\Bbar$ satisfying
$\capa(F)\geq\capa(K_\tht)$, where $K_\tht$ is a closed spherical cap
of angle $\tht\in(0,\pi)$ on $S$.
Then the authors prove that the best constant $c_n^*$ in the capacitary
trace inequality of Maz'ya's Problem 7 satisfies
\begin{align*}
 2|S|<c_n^*=\max_{0<\tht<\pi}
 \frac{\capa(K_\tht)}{\la_{K_\tht}}<n|S|.
\end{align*}
Moreover, the authors show that $c_n^*$ can be expressed in terms of
explicit integrals and finite matrices.
To obtain these results, the authors fully use Kelvin inversion, a
family of constrained minima, and a comparison of boundary traces via
truncation, spherical rearrangement, and the Poisson semigroup.
\end{minipage}
\end{center}

\section{Introduction}\label{sec:intro}

The study of capacitary estimates for Sobolev functions can be traced
back to the work of Maz'ya \cite{Mazya1963}.
Let $n\geq3$, $B:=B_1(0)\subset\R^n$, $S:=\partial B$, and $A:=|S|$.
Recall that, for any compact set $F\subset\R^n$, the \emph{Wiener
capacity} of $F$ is defined by setting
\begin{align}
 \capa(F):=\inf\left\{\int_{\R^n}|\nabla W|^2\dx:
 W\in\Lip_{\mathrm{c}}(\R^n),\ W\geq1\ \text{on }F\right\}.\label{eq:cap}
\end{align}
In particular, if $F=S$ or $F=\Bbar$, then $\capa(F)=(n-2)A$.
Let $F$ be a closed subset of $\Bbar$ and consider the following trace
inequality for $u\in\Lip(\Bbar)$ vanishing on $F$,
\begin{align}
 \capa(F)\int_S|u|^2\ds\leq c_n\int_B|\nabla u|^2\dx.\label{eq:problem}
\end{align}
By the estimate of Maz'ya and Shubin \cite[(3.13)]{MS2005} and
$\capa(F)\leq(n-2)A$, we find that \eqref{eq:problem} holds with
$c_n=2(n-1)A$.
A fundamental problem is to determine the optimal constant $c_n^*$ in
\eqref{eq:problem} for all such $F$ and $u$ (see Maz'ya \cite[Section
3.7, Problem 7]{Mazya2018}).
We refer the reader to \cite{Mazya1963,Mazya2011,MS2005} for more
studies on capacitary inequalities and their applications.

A related question in the same collection concerns Hardy inequalities
involving a capacitary distance \cite[Section 3.8, Problem 8]{Mazya2018}.
Chen et al. \cite[Theorem~1.3]{CXYYZ}
answered this question affirmatively and established the sharp
dependence of the Hardy constant on the capacity density parameter.
For each $p\in(1,\infty)$, Chen et al.
\cite[Theorems~1.3 and~1.4]{CFXYYZ} subsequently determined the full
range of orders $s>0$ for which the $L^p$ Hardy inequality involving
the relative capacitary distance holds on every open set.

On the other hand, recall that Del Pezzo, Fern\'andez Bonder, and Neves
\cite{DFN} studied optimal boundary holes for the Sobolev trace constant.
In particular, they obtained spherical caps as optimal boundary holes
for an inhomogeneous Sobolev trace quotient on $B$ under the assumption
that the surface measure of the hole is prescribed.
However, spherical rearrangement in \eqref{eq:problem} may change the
Wiener capacity of the zero set.
We should point out that $F$ may meet both $B$ and $S$.
In particular, if $F\subset B$, then the condition $u|_F=0$ imposes no
pointwise vanishing condition on $u|_S$.

The comparison of first eigenvalues via torsional rigidity is closely
related to the Kohler--Jobin inequality (see, for instance, Brasco
\cite{Brasco}).
Recently, Brandolini, de Bonis, Ferone, Piscitelli, and Volzone
\cite{BDFPV} studied the first eigenvalue of the fractional Laplacian
via generalized torsional rigidity and mass comparison.
Inspired by their work, we use a family of constrained minima and
associate a nonnegative measure on $S$ with the zero set $F$.
A key point in the proof of Theorem \ref{thm:comparison} is a
comparison of the integrals of two boundary traces over subsets of $S$
of prescribed measure (see Proposition \ref{prop:mass}).

Motivated by all of the aforementioned facts, in this article, we study
the sharp constant in \eqref{eq:problem}.
Then we prove that a closed spherical cap minimizes the first mixed
Steklov eigenvalue among all closed subsets of $\Bbar$ of prescribed
Wiener capacity in $(0,(n-2)A)$ (see Theorem \ref{thm:comparison}).
As applications, we obtain a characterization of $c_n^*$ in terms of
the angle of the Dirichlet cap and a formula for $c_n^*$ involving only
integrals and finite matrices.
In addition, we also prove that, for any $n\geq3$, $2A<c_n^*<nA$.

The remainder of this article is organized as follows.

In Section \ref{sec:variational}, we first recall the variational
characterization of the first mixed Steklov eigenvalue $\la_F$.
Moreover, we show that the constrained minimum $Y_F(\al)$ is
continuously differentiable on $(-\infty,\la_F)$ and tends to zero as
$\al\uparrow\la_F$ under the assumptions of Lemma \ref{lem:Y}.
Then we establish the relation between $\capa(F)$ and
$Y_F(-\frac{n-2}{2})$ in Proposition \ref{prop:start}.

The purpose of Section \ref{sec:comparison} is to establish the
comparison of $\la_F$ with the first eigenvalue corresponding to a
spherical cap, which is exactly Theorem \ref{thm:comparison}.
To prove Theorem \ref{thm:comparison}, we first establish a
distributional identity for the boundary trace (see Lemma
\ref{lem:defect}).
Next, we estimate the contribution of the measure in this identity when
the zero set is a closed spherical cap.
By Lemma \ref{lem:short}, we find that this contribution is $O(t^2)$ on
compact subsets of the complementary open cap as $t\downarrow0$,
whereas the contribution of a positive constant source is of order $t$.
Then we use this estimate, spherical rearrangement, and the derivative
formula for $Y_F$ to obtain the desired result.

In Section \ref{sec:endpoints}, we establish the sharp capacitary trace
inequality on $B$ (see Theorem \ref{thm:sharp}).
To this end, we first compute the capacity of a spherical cap via the
minimizer at $\al=-\frac{n-2}{2}$.
Next, we estimate the quotient of the capacity of a spherical cap by
its first mixed Steklov eigenvalue as the angle tends to zero or $\pi$.
Finally, we use finite-dimensional approximations to obtain an integral
formula for $c_n^*$ in Section \ref{sec:formula} (see Corollary
\ref{cor:integral}).

At the end of this section, we make some conventions on notation.
Let $m:=n-2$.
We use $\mathbb S^{d-1}$ to denote the unit sphere in $\R^d$.
We also use $\sigma$ to denote surface area measure on the sphere under
consideration.
For any measurable set $E\subset S$, let $|E|:=\sigma(E)$.
We use $\ind_E$ to denote the characteristic function of a measurable
set $E\subset S$ and $\|\cdot\|_p$ to denote the norm of
$L^p(S,\sigma)$.
We use $\Lip_{\mathrm{c}}(\R^n)$ to denote the set of all compactly
supported Lipschitz functions on $\R^n$.
For any $s\in\R$, let $s_+:=\max\{s,0\}$.
We always denote by $C$ a positive constant which is independent of the
main parameters involved, but it may vary from line to line.
Finally, in all subsequent proofs we retain the notation introduced in
the relevant statement.

\section{Wiener Capacity and Mixed Steklov Eigenvalues}\label{sec:variational}

In this section, we recall the definition of the first mixed Steklov
eigenvalue $\la_F$.
Then we introduce a family of constrained minima $Y_F(\al)$ and study
the relationship between $Y_F$, $\la_F$, and $\capa(F)$.

\subsection{The first mixed Steklov eigenvalue and an estimate of Wiener capacity}

We begin with the concept of the first mixed Steklov eigenvalue.
Let $T$ denote the trace operator on $S$.
For any closed set $F\subset\Bbar$, let
\begin{align*}
V_F:=\overline{\{u\in\Lip(\Bbar):u|_F=0\}}^{\,H^1(B)}\quad\text{and}\quad
\en(u):=\int_B|\nabla u|^2\dx.
\end{align*}
The \emph{first mixed Steklov eigenvalue} associated with $F$ is defined by setting
\begin{align}
 \la_F:=\inf_{\substack{u\in V_F\\Tu\ne0}}
 \frac{\en(u)}{\|Tu\|_2^2},\label{eq:lambda}
\end{align}
where $\inf\emptyset:=\infty$.
We point out that the definition of $V_F$ does not require the
existence of a normal vector on $F$.
In particular, if $F$ has zero volume in $B$, then the condition
$u|_F=0$ may still affect $\la_F$.
Without loss of generality, we may assume that the functions under
consideration are real valued.
Indeed, for any complex-valued $u\in H^1(B)$, $\|T|u|\|_2=\|Tu\|_2$ and
$\en(|u|)\leq\en(u)$.
By the continuity of $T$ and the definitions of $V_F$ and $\la_F$, we find that
\begin{align}
 c_n^*=\sup_{\substack{F\subset\Bbar\ {\rm closed}\\\capa(F)>0}}
 \frac{\capa(F)}{\la_F},\label{eq:sup}
\end{align}
where the quotient is understood to be zero if $\la_F=\infty$.

Fix $\xi\in S$.
For any $\tht\in(0,\pi)$, let
\begin{align*}
 K_\tht:=\{x\in S:x\cdot\xi\geq\cos\tht\},\quad
 G_\tht:=S\setminus K_\tht,\quad\text{and}\quad \la_\tht:=\la_{K_\tht}.
\end{align*}
Observe that $K_\tht$ is the \emph{closed Dirichlet cap} of angle
$\tht$ and $G_\tht$ is the open cap centered at $-\xi$.
In this case, $\la_\tht$ is the first eigenvalue of the mixed problem
\begin{align*}
 \Delta u=0\quad\text{in }B,\quad
 u=0\quad\text{on }K_\tht,\quad\text{and}\quad
 \partial_{\mathbf n}u=\la u\quad\text{on }G_\tht,
\end{align*}
where $\mathbf n$ denotes the outward unit normal to $S$ and the
problem is understood in the weak sense in $V_{K_\tht}$.

Next, we estimate $\capa(F)$ via the Kelvin transform.
For any $x\ne0$, let $\mathcal K w(x):=|x|^{-m}w(\frac{x}{|x|^2})$
denote the \emph{Kelvin transform} of $w$ at $x$.
Then we have the following lemma.

\begin{lemma}\label{lem:reflection}
For any closed set $F\subset\Bbar$, we have
\begin{align}
 \capa(F)\leq\inf_{u\in V_F}
 \left[2\en(u)+m\|1-Tu\|_2^2\right].\label{eq:reflect}
\end{align}
Moreover, if $F\subset S$, then equality holds in \eqref{eq:reflect}.
\end{lemma}

\begin{proof}
To prove the present lemma, we first claim that, for any $w\in\Lip(\Bbar)$,
\begin{align}
 \int_{\R^n\setminus\Bbar}|\nabla\mathcal K w|^2\dx
 =\en(w)+m\|Tw\|_2^2.\label{eq:kelvin}
\end{align}
Indeed, by the change of variables $x=r\omega$ and $s=\frac{1}{r}$, we
find that the angular parts of the two Dirichlet integrals coincide.
Using the definition of $\mathcal K$, $n=m+2$, and $m>0$, we find that
\begin{align*}
 &\int_{\R^n\setminus\Bbar}|\nabla\mathcal K w|^2\dx-\en(w)\\
 &\quad=\int_S\int_0^1 s^{n-1}
 \left[\left(\partial_s w+\frac{m}{s}w\right)^2
 -(\partial_s w)^2\right]\dd s\dd\sigma(\omega)\\
 &\quad=m\int_S\int_0^1
 \left[2s^m w\partial_s w+ms^{m-1}w^2\right]\dd s\dd\sigma(\omega)\\
 &\quad=m\int_S\int_0^1\partial_s(s^m w^2)\dd s\dd\sigma(\omega)
 =m\|Tw\|_2^2.
\end{align*}
This finishes the proof of the above claim.

Next, we show \eqref{eq:reflect}.
To this end, let $u\in\Lip(\Bbar)$ satisfy $u|_F=0$ and let
\begin{align*}
 W(x):=\begin{cases}
 1-u(x),&x\in\Bbar,\\
 \mathcal K(1-u)(x),&x\in\R^n\setminus\Bbar
 \end{cases}.
\end{align*}
Notice that the two traces agree on $S$ and $W|_F=1$.
For any $R>1$, let $\zeta$ be a Lipschitz cutoff equal to one on $B_R$,
vanishing outside $B_{2R}$, and satisfying $0\leq\zeta\leq1$ and
$|\nabla\zeta|\leq\frac{C}{R}$.
Since $W(x)=O(|x|^{-m})$ as $|x|\to\infty$, we find that
\begin{align*}
 \int_{\R^n}|W\nabla\zeta|^2\dx
 &\leq\frac{C}{R^2}\int_{B_{2R}\setminus B_R}|x|^{-2m}\dx
 \leq CR^{n-2-2m}=CR^{-m}\longrightarrow0.
\end{align*}
From this, \eqref{eq:cap}, the dominated convergence theorem, and
\eqref{eq:kelvin}, we deduce that
\begin{align*}
 \capa(F)&\leq\lim_{R\to\infty}
 \int_{\R^n}|\nabla(\zeta W)|^2\dx\\
 &=\en(1-u)+\int_{\R^n\setminus\Bbar}
 |\nabla\mathcal K(1-u)|^2\dx\\
 &=2\en(u)+m\|1-Tu\|_2^2.
\end{align*}
By this and the definition of $V_F$, we conclude that \eqref{eq:reflect} holds.

Now, we show that equality holds in \eqref{eq:reflect} when $F\subset S$.
To this end, let $W$ be any admissible function in \eqref{eq:cap}.
Without loss of generality, we may assume that $0\leq W\leq1$.
Indeed, truncation to $[0,1]$ preserves admissibility and does not
increase the energy.
Let
\begin{align*}
 u_1:=1-W|_B,\quad
 u_2:=1-\mathcal K(W|_{\R^n\setminus B}),\quad\text{and}\quad
 u:=\frac{u_1+u_2}{2}.
\end{align*}
Since $W$ has compact support and inversion fixes $S$ pointwise, we
have $u_2=1$ near the origin, $u_1,u_2\in\Lip(\Bbar)$, $Tu_1=Tu_2$, and
$u_1|_F=u_2|_F=0$.
Then, by \eqref{eq:kelvin} and the convexity of $\en$, we conclude that
\begin{align*}
 \int_{\R^n}|\nabla W|^2\dx
 &=\en(u_1)+\en(u_2)+m\|1-Tu_2\|_2^2\\
 &\geq2\en(u)+m\|1-Tu\|_2^2\\
 &\geq\inf_{u\in V_F}\left[2\en(u)+m\|1-Tu\|_2^2\right].
\end{align*}
From this and \eqref{eq:cap}, we deduce that the reverse inequality in
\eqref{eq:reflect} holds.
This completes the proof of Lemma \ref{lem:reflection}.
\end{proof}

\begin{remark}
If $F\cap B\ne\emptyset$, then the function $u_2$ in the proof of Lemma
\ref{lem:reflection} need not vanish on $F$.
In this case, the one-sided estimate in \eqref{eq:reflect} suffices for
the proof of Theorem \ref{thm:comparison}.
\end{remark}

Then we recall the concept of the Dirichlet-to-Neumann operator.
For any $f\in H^{\frac{1}{2}}(S)$, let $\har f$ denote its harmonic
extension to $B$.
The \emph{Dirichlet-to-Neumann operator} $\Lambda$ is defined by setting
\begin{align*}
 \inner{\Lambda f}{g}:=\int_B\nabla\har f\cdot\nabla\har g\dx,
 \qquad f,g\in H^{\frac{1}{2}}(S).
\end{align*}
If $u\in H^1(B)$ and $Tu=f$, then $u-\har f\in H^1_0(B)$ and
$\inner{\Lambda f}{f}\leq\en(u)$.
For any integer $k\geq0$, let $f_k$ denote the orthogonal projection of
$f$ onto the space of spherical harmonics of degree $k$.
Moreover, let $\overline f:=\av{f}$.
Using $\har f_k(r\omega)=r^kf_k(\omega)$, orthogonality for finite
sums, and a density argument, we find that
\begin{align}
 \inner{\Lambda f}{f}
 &=\sum_{k=1}^\infty k\|f_k\|_2^2
 \geq\sum_{k=1}^\infty\|f_k\|_2^2
 =\|f-\overline f\|_2^2.\label{eq:spectrum}
\end{align}

The following lemma plays a key role in the proof of Theorem \ref{thm:sharp}.

\begin{lemma}\label{lem:bound}
Let $u\in V_F$ and let $f:=Tu$ satisfy $\|f\|_2^2=A$.
Moreover, let $e:=\frac{\en(u)}{A}$.
Then
\begin{align}
 \frac{\capa(F)}{A}\leq m\frac{2e+m(1-\overline f^{\,2})}{2e+m}
 \leq\frac{mn e}{2e+m}.\label{eq:bound}
\end{align}
In particular, if $\capa(F)>0$, then $\la_F>0$.
Moreover, if $\capa(F)=mA$, then $T(V_F)=\{0\}$.
\end{lemma}

\begin{proof}
Using Lemma \ref{lem:reflection} with $u$ replaced by $tu$, $t\in\R$,
the normalization of $f$, and \eqref{eq:spectrum}, we find that
\begin{align*}
 \frac{\capa(F)}{A}
 &\leq\inf_{t\in\R}\left[2et^2+\frac{m}{A}\int_S|1-tf|^2\ds\right]\\
 &=\inf_{t\in\R}\left[(2e+m)t^2-2m\overline f t+m\right]\\
 &=m-\frac{m^2\overline f^{\,2}}{2e+m}
 =m\frac{2e+m(1-\overline f^{\,2})}{2e+m}\\
 &\leq m\frac{2e+\frac{m}{A}\inner{\Lambda f}{f}}{2e+m}
 \leq\frac{mn e}{2e+m}.
\end{align*}
From this and \eqref{eq:lambda}, we deduce that $\capa(F)\leq nA\la_F$
whenever $\la_F<\infty$.
Moreover, if $T(V_F)\ne\{0\}$, then we may assume that $\overline f>0$
by taking the modulus and normalizing.
Thus, by the first inequality in \eqref{eq:bound}, we find that $\capa(F)<mA$.
This completes the proof of Lemma \ref{lem:bound}.
\end{proof}

Lemma~\ref{lem:bound} yields the lower bound
$\la_F\geq\capa(F)/(nA)$ for the first mixed Steklov eigenvalue.
The denominator in \eqref{eq:lambda} is the squared $L^2(S)$ norm
of the trace. For related lower bounds in terms of capacitary
inradii for Rayleigh quotients with a volume integral in the
denominator, see \cite[Corollary~6.3]{CXYYZ} and
\cite[Theorem~1.6(i)]{CFXYYZ}.

\subsection{A family of constrained minima}

In this subsection, we assume that $\capa(F)>0$ and $T(V_F)\ne\{0\}$.
The aim of this subsection is to establish the differentiability of
$Y_F$ and an estimate of $\capa(F)$ in terms of $Y_F(-\frac{m}{2})$.
For any $\al<\la_F$ and $u,v\in V_F$, let
\begin{align*}
 Q_\al(u,v):=\int_B\nabla u\cdot\nabla v\dx-\al\int_S Tu\,Tv\ds\quad\text{and}\quad
 Q_\al(u):=Q_\al(u,u).
\end{align*}
Moreover, let
\begin{align}
 Y_F(\al):=\min_{\substack{u\in V_F\\\int_S Tu\ds=1}}Q_\al(u).\label{eq:Y}
\end{align}
Notice that $\frac{1}{Y_F(\al)}$ is a \emph{generalized torsional
rigidity} with a boundary source.
Recall that the trace operator $T\colon H^1(B)\to L^2(S)$ is compact.
Moreover, for any $u\in H^1(B)$,
\begin{align}
 \|u\|_{H^1(B)}^2\leq C_n\left[\en(u)+\|Tu\|_2^2\right].\label{eq:tracecontrol}
\end{align}
Otherwise, there exists a sequence of functions of unit norm in
$H^1(B)$ such that the right-hand side of \eqref{eq:tracecontrol} tends
to zero.
By compactness in $L^2(B)$ and convergence of the gradients to zero in
$L^2(B)$, we find that a subsequence converges in $H^1(B)$ to a
constant.
However, by the continuity of the trace, this constant has both zero
trace and unit norm in $H^1(B)$, which is a contradiction.
From \eqref{eq:lambda}, Lemma \ref{lem:bound}, and
\eqref{eq:tracecontrol}, we deduce that, for any $\al<\la_F$ and $u\in
V_F$,
\begin{align*}
 Q_\al(u)&\geq\left(1-\frac{\al_+}{\la_F}\right)\en(u)
 \geq\frac{\la_F-\al_+}{C_n(\la_F+1)}\|u\|_{H^1(B)}^2.
\end{align*}
Then we have the following lemma.

\begin{lemma}\label{lem:Y}
For any $\al<\la_F$, the minimum in \eqref{eq:Y} is positive and is
attained at a unique minimizer $u_\al$, which is nonnegative.
Let $f_\al:=Tu_\al$.
Then, for any $z\in V_F$,
\begin{align}
 \int_B\nabla u_\al\cdot\nabla z\dx
 =\int_S[\al f_\al+Y_F(\al)]Tz\ds.\label{eq:euler}
\end{align}
Moreover, $Y_F$ is continuously differentiable on $(-\infty,\la_F)$ and
\begin{align}
 Y_F'(\al)=-\|f_\al\|_2^2\quad\text{and}\quad
 \lim_{\al\uparrow\la_F}Y_F(\al)=0.\label{eq:Yder}
\end{align}
\end{lemma}

\begin{proof}
By the definition of $V_F$ and the continuity of the modulus in
$H^1(B)$, we find that $|u|\in V_F$ for any $u\in V_F$.
Since $T(V_F)\ne\{0\}$, it follows that the constraint in \eqref{eq:Y}
can be satisfied by taking the modulus and rescaling.
Then, by the coercivity of $Q_\al$, the continuity of $T$, the direct
method of the calculus of variations, and strict convexity, we conclude
that $Y_F(\al)>0$ and the minimizer $u_\al$ exists and is unique.
By the definition of $Y_F(\al)$, we find that
\begin{align*}
 Y_F(\al)
 &\leq Q_\al\left(\frac{|u_\al|}{\int_S|f_\al|\ds}\right)
 =\frac{Q_\al(u_\al)}{(\int_S|f_\al|\ds)^2}\\
 &\leq\frac{Q_\al(u_\al)}{(\int_S f_\al\ds)^2}
 =Y_F(\al).
\end{align*}
From this and the uniqueness of $u_\al$, we deduce that $u_\al\geq0$.
Observe that, for any $z\in V_F$, the trace of $z-u_\al\int_S Tz\ds$
has integral zero.
Then, by the first variation in this direction and \eqref{eq:Y}, we find that
\begin{align*}
 \int_B\nabla u_\al\cdot\nabla z\dx-\al\int_S f_\al Tz\ds
 &=Q_\al(u_\al,z)
 =Q_\al(u_\al)\int_S Tz\ds\\
 &=Y_F(\al)\int_S Tz\ds.
\end{align*}
This implies \eqref{eq:euler}.

Next, we show the first assertion in \eqref{eq:Yder}.
To this end, for any $\al,\beta<\la_F$, let $w:=u_\beta-u_\al$.
Using \eqref{eq:euler} twice and $\int_S Tw\ds=0$, we find that
\begin{align*}
 Q_\al(w)
 &=Q_\beta(u_\beta,w)-Q_\al(u_\al,w)
   +(\beta-\al)\int_S f_\beta\,Tw\ds\\
 &=(\beta-\al)\int_S f_\beta\,Tw\ds
 \leq|\beta-\al|\,\|f_\beta\|_2\|Tw\|_2.
\end{align*}
Moreover, by \eqref{eq:Y} with a fixed admissible function and the
locally uniform coercivity of $Q_\beta$, we find that $u_\beta$ is
locally bounded in $H^1(B)$.
From this, the preceding estimate, and coercivity, we deduce that
$u_\beta\to u_\al$ in $H^1(B)$ as $\beta\to\al$.
Using \eqref{eq:euler} with $z=u_\beta$ and the corresponding identity
with $\al$ and $\beta$ interchanged, we conclude that
\begin{align*}
 Y_F(\al)-Y_F(\beta)
 &=Q_\al(u_\al,u_\beta)-Q_\beta(u_\beta,u_\al)
 =(\beta-\al)\int_S f_\al f_\beta\ds.
\end{align*}
Letting $\beta\to\al$ and using the continuity of the trace, we
conclude that $Y_F'(\al)=-\|f_\al\|_2^2$ and $Y_F'$ is continuous.

Now, we prove the second assertion in \eqref{eq:Yder}.
Indeed, by \eqref{eq:tracecontrol} and the compactness of $T$, we find
that the infimum in \eqref{eq:lambda} is attained by normalizing the
traces in $L^2(S)$.
Let $w_F$ denote a nonnegative minimizer obtained by taking the modulus
and normalizing the trace integral to one.
Then, by \eqref{eq:Y} and \eqref{eq:lambda}, we find that
\begin{align*}
 0<Y_F(\al)&\leq Q_\al(w_F)
 =\en(w_F)-\al\|Tw_F\|_2^2\\
 &=(\la_F-\al)\|Tw_F\|_2^2\longrightarrow0
 \qquad(\al\uparrow\la_F).
\end{align*}
This completes the proof of Lemma \ref{lem:Y}.
\end{proof}

Now, we present the main result of this subsection.

\begin{proposition}\label{prop:start}
Let $\al_0:=-\frac{m}{2}$.
Then
\begin{align}
 \capa(F)\leq mA-\frac{m^2}{2Y_F(\al_0)}.\label{eq:start}
\end{align}
Moreover, if $F\subset S$, then equality holds in \eqref{eq:start}.
In particular, if $\capa(F)\geq\capa(K_\tht)$, then $Y_F(\al_0)\geq
Y_{K_\tht}(\al_0)$.
\end{proposition}

\begin{proof}
For any $u\in V_F$, let $s:=\int_S Tu\ds$.
By the homogeneity of $Q_{\al_0}$ when $s\ne0$ and its coercivity when
$s=0$, we find that
\begin{align*}
 \inf_{\substack{u\in V_F\\\int_S Tu\ds=s}}Q_{\al_0}(u)
 =s^2Y_F(\al_0).
\end{align*}
Then, using Lemma \ref{lem:reflection}, the definition of $Q_{\al_0}$,
and the above identity, we conclude that
\begin{align*}
 \capa(F)
 &\leq\inf_{u\in V_F}\left[2\en(u)+m\|1-Tu\|_2^2\right]\\
 &=\inf_{s\in\R}\left\{
 2\inf_{\substack{u\in V_F\\\int_S Tu\ds=s}}Q_{\al_0}(u)-2ms+mA\right\}\\
 &=\inf_{s\in\R}\left[2s^2Y_F(\al_0)-2ms+mA\right]
 =mA-\frac{m^2}{2Y_F(\al_0)}.
\end{align*}
Notice that the last infimum is attained at $s=\frac{m}{2Y_F(\al_0)}$.
If $F\subset S$, then, by Lemma \ref{lem:reflection}, we have equality
in \eqref{eq:start}.
From this and the strict monotonicity of $y\mapsto mA-\frac{m^2}{2y}$
on $(0,\infty)$, we deduce that $Y_F(\al_0)\geq Y_{K_\tht}(\al_0)$
whenever $\capa(F)\geq\capa(K_\tht)$.
This completes the proof of Proposition \ref{prop:start}.
\end{proof}

\section{Comparison of the First Mixed Steklov Eigenvalues}\label{sec:comparison}

In this section, we establish a comparison theorem for the first mixed
Steklov eigenvalues via spherical rearrangement and the Poisson
semigroup.
In what follows, let $K:=K_\tht$ and $G:=G_\tht$ with $\tht\in(0,\pi)$.
Since $T$ is continuous, it follows that any function in $T(V_K)$
vanishes almost everywhere on $K$.
From this and Lemma \ref{lem:reflection}, we deduce that
\begin{align*}
 \capa(K)&=\inf_{u\in V_K}\left[2\en(u)+m\|1-Tu\|_2^2\right]
 \geq m\int_K1\ds=m|K|>0.
\end{align*}
Moreover, by $C_{\mathrm{c}}^\infty(G)\subset T(V_K)$ and Lemma
\ref{lem:bound}, we find that $0<\la_K<\infty$.
Then we have the following first main result of this article.

\begin{theorem}\label{thm:comparison}
Let $\tht\in(0,\pi)$ and let $F$ be a closed subset of $\Bbar$.
If $\capa(F)\geq\capa(K_\tht)$, then
\begin{align}
 \la_F\geq\la_\tht.\label{eq:maincomp}
\end{align}
In particular, a closed spherical cap minimizes $\la_F$ among all
closed subsets $F$ of $\Bbar$ of any given capacity in $(0,mA)$.
\end{theorem}

\begin{remark}
\textup{(i)} The proof of Theorem \ref{thm:comparison} is based on a
comparison of the constrained minima in \eqref{eq:Y}.
By Proposition \ref{prop:start}, we find that $Y_F(\al_0)\geq
Y_K(\al_0)$ when $\capa(F)\geq\capa(K)$ and $T(V_F)\ne\{0\}$.
From Lemma \ref{lem:Y}, it follows that, to compare the first
eigenvalues, we only need to prove
\begin{align*}
 Y_F(\al)\geq Y_K(\al)\qquad
 \left[\al_0\leq\al<\min\{\la_F,\la_K\}\right].
\end{align*}
To this end, we compare the $L^2(S)$ norms of the traces of the
corresponding minimizers when $Y_F(\al)\leq Y_K(\al)$.

\textup{(ii)} For instance, let $0<r<1$ and consider the interior zero
set $F:=\overline{B_r(0)}$.
Using integration along rays and the Cauchy--Schwarz inequality, we
find that, for any $u\in\Lip(\Bbar)$ vanishing on $F$,
\begin{align*}
 \int_S|Tu|^2\ds
 &=\int_S\left|\int_r^1\partial_s u(s\omega)\dd s\right|^2\dd\sigma(\omega)\\
 &\leq\int_r^1s^{1-n}\dd s
 \int_S\int_r^1|\partial_s u(s\omega)|^2s^{n-1}\dd s\dd\sigma(\omega)\\
 &\leq\frac{1-r^m}{mr^m}\en(u).
\end{align*}
Notice that equality holds for the radial harmonic function on the
annulus with values zero and one on its inner and outer boundaries,
respectively, extended by zero to $B_r(0)$.
From this, \eqref{eq:lambda}, and the scaling of Wiener capacity, we deduce that
\begin{align*}
 \la_F=\left(\int_r^1s^{1-n}\dd s\right)^{-1}
 =\frac{mr^m}{1-r^m}\quad\text{and}\quad
 \frac{\capa(F)}{\la_F}=A(1-r^m)\longrightarrow A
 \quad(r\downarrow0).
\end{align*}
On the other hand, using \eqref{eq:q}, Lemma \ref{lem:capformula}, and
Theorem \ref{thm:sharp}\textup{(ii)} below, we obtain
\begin{align*}
 \lim_{\tht\downarrow0}\frac{\capa(K_\tht)}{\la_\tht}
 =A\lim_{\tht\downarrow0}R(\tht)=2A.
\end{align*}
\end{remark}

\subsection{A measure associated with the zero set}

To show Theorem \ref{thm:comparison}, we first establish some technical lemmas.
In what follows, we identify a function on $S$ with the measure having
this function as its density with respect to $\sigma$ in distributional
identities.
We first consider the distribution $\al f+a-\Lambda f$ associated with
a nonnegative solution $u$ of \eqref{eq:weak} and its trace $f$.

\begin{lemma}\label{lem:defect}
Let $F\subset\Bbar$ be closed and let $u\in V_F$ be nonnegative with $f:=Tu$.
Assume that, for some $\al\in\R$ and $a\geq0$,
\begin{align}
 \int_B\nabla u\cdot\nabla z\dx
 =\int_S(\al f+a)Tz\ds\qquad(z\in V_F).\label{eq:weak}
\end{align}
Then there exists a finite nonnegative measure $\mu$ on $S$ such that
\begin{align}
 \Lambda f=\al f+a-\mu\quad\text{in }\mathscr D'(S)\quad\text{and}\quad
 \mu(S)=\al\int_S f\ds+aA.\label{eq:defect}
\end{align}
Moreover, if $F\subset S$, then $\supp\mu\subset F$.
\end{lemma}

\begin{proof}
Let $\psi\in C^\infty(S)$ be nonnegative and let $h:=\har\psi$.
Notice that $h\geq0$ on $\Bbar$ but $h$ need not vanish on $F\cap B$.
For any positive integer $j$, let $z_j:=\min\{h,ju\}$.
We claim that $z_j\in V_F$ and $Tz_j=\min\{\psi,jf\}$.
Indeed, by the definition of $V_F$, we find that $u$ can be
approximated in $H^1(B)$ by Lipschitz functions vanishing on $F$.
Since $h\geq0$, we have the same vanishing property for the minimum of
$h$ and $j$ times each approximating function.
From this and the continuity of truncation in $H^1(B)$ and of the trace
operator, we deduce that the above claim holds.

Using \eqref{eq:weak} with $z=z_j$ and the Sobolev chain rule, we find that
\begin{align*}
 \int_S(\al f+a)\min\{\psi,jf\}\ds
 &=\int_B\nabla u\cdot\nabla z_j\dx\\
 &=\int_{\{ju\geq h\}}\nabla u\cdot\nabla h\dx
   +j\int_{\{ju<h\}}|\nabla u|^2\dx\\
 &\geq\int_{\{ju\geq h\}}\nabla u\cdot\nabla h\dx.
\end{align*}
Using the harmonicity of $h$, $u-\har f\in H^1_0(B)$, the fact that
$\nabla u=0$ almost everywhere on $\{u=0\}$, the above estimate, and
the Lebesgue dominated convergence theorem, we conclude that
\begin{align}
 \inner{\Lambda f}{\psi}
 &=\int_B\nabla u\cdot\nabla h\dx
 =\lim_{j\to\infty}\int_{\{ju\geq h\}}\nabla u\cdot\nabla h\dx\notag\\
 &\leq\lim_{j\to\infty}\int_S(\al f+a)\min\{\psi,jf\}\ds\notag\\
 &=\int_{\{f>0\}}(\al f+a)\psi\ds
 \leq\int_S(\al f+a)\psi\ds.\label{eq:truncation}
\end{align}
Since $a\int_{\{f=0\}}\psi\ds\geq0$, it follows that the last
inequality in \eqref{eq:truncation} holds even when $\al<0$.
This implies that $\mu:=\al f+a-\Lambda f$ is a positive distribution
on the compact sphere $S$ and hence a finite nonnegative measure.
By $\inner{\Lambda f}{1}=0$, we find that the second equality in
\eqref{eq:defect} holds.
Moreover, if $F\subset S$, then $\har\psi\in V_F$ for any $\psi\in
C_{\mathrm{c}}^\infty(S\setminus F)$.
Then, by \eqref{eq:weak} with $z=\har\psi$, we conclude that
$\inner{\mu}{\psi}=0$ and hence $\supp\mu\subset F$.
This completes the proof of Lemma \ref{lem:defect}.
\end{proof}

\subsection{The Poisson semigroup and spherical rearrangement}

In this subsection, we first estimate the contribution of the measure
in \eqref{eq:defect} on compact subsets of $G$.
Then we establish a comparison of Poisson averages via spherical rearrangement.
For any $t>0$, let $P_t:=e^{-t\Lambda}$.
By the definition of the \emph{Poisson semigroup} and the spherical
harmonic expansion, we find that
\begin{align}
 P_tf(x)=\har f(e^{-t}x)
 =\int_S p_t(x,y)f(y)\dd\sigma(y)\quad(x\in S)\quad\text{and}\quad
 p_t(x,y)=\frac{1-e^{-2t}}{A|x-e^{-t}y|^n}.\label{eq:poisson}
\end{align}
In what follows, we also use the kernel $p_t$ to define $P_t$ on finite measures.
Then we have the following lemma.

\begin{lemma}\label{lem:short}
Assume that $f\in H^{\frac{1}{2}}(S)$ satisfies the equation in
\eqref{eq:defect} with $\mu\geq0$.
Then, for any $t>0$,
\begin{align}
 f=e^{\al t}P_tf+a\beta_t-\mathcal R_t\mu\quad\text{in }L^1(S),\quad
 \beta_t:=\int_0^t e^{\al r}\dd r,\quad\text{and}\quad
 \mathcal R_t\mu:=\int_0^t e^{\al r}P_r\mu\dd r.\label{eq:duhamel}
\end{align}
In particular, if $f\geq0$, then $f\in L^\infty(S)$.
If $\supp\mu\subset K$ and $L$ is a compact subset of $G$, then
\begin{align}
 0\leq\mathcal R_t\mu(x)\leq Ct^2\qquad(x\in L,\ 0<t\leq1),\label{eq:local}
\end{align}
where $C$ depends only on $n$, $\al$, $\mu(S)$, and $\operatorname{dist}(L,K)$.
\end{lemma}

\begin{proof}
By the definition of $P_r$, \eqref{eq:defect}, and $P_r1=1$, we
conclude that, for any $0<\varepsilon<t$,
\begin{align*}
 e^{\al t}P_tf-e^{\al\varepsilon}P_\varepsilon f
 &=\int_\varepsilon^t\frac{d}{dr}(e^{\al r}P_rf)\dd r\\
 &=\int_\varepsilon^t e^{\al r}P_r(\al f-\Lambda f)\dd r
 =\int_\varepsilon^t e^{\al r}(P_r\mu-a)\dd r.
\end{align*}
Letting $\varepsilon\downarrow0$ and using $P_\varepsilon f\to f$ in
$L^2(S)$ and $\|P_r\mu\|_1=\mu(S)$, we conclude that \eqref{eq:duhamel}
holds in $L^1(S)$.
If $f\geq0$, then, by \eqref{eq:duhamel} with $t=1$ and \eqref{eq:poisson}, we have
\begin{align*}
 0\leq f\leq e^\al P_1f+a\beta_1
 \leq e^\al\|p_1\|_{L^\infty(S\times S)}\|f\|_1+a\beta_1.
\end{align*}
This implies that $f\in L^\infty(S)$.

Next, we show \eqref{eq:local}.
Observe that, for any $x\in L$, $y\in K$, and $0<r\leq1$,
\begin{align*}
 |x-e^{-r}y|^2
 &=(1-e^{-r})^2+e^{-r}|x-y|^2
 \geq e^{-1}[\operatorname{dist}(L,K)]^2.
\end{align*}
From this, \eqref{eq:poisson}, $1-e^{-2r}\leq2r$, and $\supp\mu\subset
K$, we deduce that
\begin{align*}
 0\leq\mathcal R_t\mu(x)
 &=\int_0^t e^{\al r}\int_K p_r(x,y)\dd\mu(y)\dd r\\
 &\leq\frac{2e^{\al_++\frac{n}{2}}\mu(S)}
 {A[\operatorname{dist}(L,K)]^n}\int_0^t r\dd r
 \leq Ct^2.
\end{align*}
This completes the proof of Lemma \ref{lem:short}.
\end{proof}

For any $s\in(0,A)$, let $C_s$ denote the open cap centered at $-\xi$ of area $s$.
Moreover, let $C_0:=\emptyset$ and $C_A:=S$.
In particular, $C_{|G|}=G$.
For any nonnegative $f,g\in L^1(S)$ and $s\in[0,A]$, let
\begin{align*}
 U(s):=\sup_{\substack{E\subset S\ {\rm measurable}\\|E|=s}}\int_E f\ds
 \quad\text{and}\quad V(s):=\int_{C_s}g\ds.
\end{align*}
We point out that the definition of $V$ requires neither symmetry nor
monotonicity of $g$.
We also need the following lemma.

\begin{lemma}\label{lem:rearr}
If $U(s)\leq kV(s)$ for some $k>0$ and all $s\in[0,A]$, then
\begin{align}
 \int_E P_tf\ds\leq k\int_{C_s}P_tg\ds
 \qquad(t>0,\ |E|=s).\label{eq:propagate}
\end{align}
\end{lemma}

\begin{proof}
Let $f^\#$ denote the \emph{symmetric decreasing rearrangement} of $f$ about $-\xi$.
Then, for any $\tau\geq0$, $\{f^\#>\tau\}=C_{|\{f>\tau\}|}$ up to a set
of measure zero.
Notice that, for any fixed $t>0$, $p_t(x,y)$ is a bounded increasing
function of $x\cdot y$.
Then, by the spherical rearrangement inequality of Baernstein and
Taylor \cite[Theorem 2]{BT} and the symmetry of $p_t$, we conclude that
\begin{align*}
 \int_E P_tf\ds
 &\leq\int_{C_s}P_tf^\#\ds
 =\int_S f^\#P_t\ind_{C_s}\ds.
\end{align*}

Let $w:=P_t\ind_{C_s}$.
We claim that $w$ is nonincreasing in the distance from $-\xi$.
To this end, let $x$ be closer to $-\xi$ than $x'$ and let $\rho$
denote the reflection interchanging $x$ and $x'$.
Let $H$ denote the hemisphere containing $x$ bounded by the reflecting hyperplane.
Observe that, for any $y\in H$, $p_t(x,y)\geq p_t(x',y)$ and
$\ind_{C_s}(y)\geq\ind_{C_s}(\rho y)$.
Using the change of variables $y\mapsto\rho y$ and the above two
inequalities, we find that
\begin{align*}
 w(x)-w(x')
 &=\int_S[p_t(x,y)-p_t(x',y)]\ind_{C_s}(y)\dd\sigma(y)\\
 &=\int_H[p_t(x,y)-p_t(x',y)]
 [\ind_{C_s}(y)-\ind_{C_s}(\rho y)]\dd\sigma(y)\geq0.
\end{align*}
Moreover, by invariance under rotations fixing $-\xi$, we find that $w$
takes equal values at equal distances from $-\xi$.
This finishes the proof of the above claim.

Notice that $\int_{C_r}f^\#\ds=U(r)$ for any $r\in[0,A]$ and the
superlevel sets of $w$ are concentric caps up to sets of measure zero.
Then, using the layer-cake representation, the assumption on $U$ and
$V$, and the symmetry of $p_t$, we conclude that
\begin{align*}
 \int_E P_tf\ds
 &\leq\int_S f^\#w\ds
 =\int_0^\infty U(|\{w>\tau\}|)\dd\tau\\
 &\leq k\int_0^\infty V(|\{w>\tau\}|)\dd\tau
 =k\int_S gw\ds=k\int_{C_s}P_tg\ds.
\end{align*}
This proves \eqref{eq:propagate}.
This completes the proof of Lemma \ref{lem:rearr}.
\end{proof}

\subsection{Mass comparison and proof of Theorem \ref{thm:comparison}}

In this subsection, we establish a mass comparison for the traces of
the minimizers in \eqref{eq:Y}.
A key point in the proof of Theorem \ref{thm:comparison} is the
following estimate of $U$ in terms of $V$.

\begin{proposition}\label{prop:mass}
Let $f,g\in H^{\frac{1}{2}}(S)$ be nonnegative with $\int_S f\ds=\int_S
g\ds=1$ and $g=0$ almost everywhere on $K$.
Suppose that
\begin{align*}
 \Lambda f=\al f+a-\mu\quad\text{and}\quad \Lambda g=\al g+b-\nu
 \quad\text{in }\mathscr D'(S),
\end{align*}
where $\al\in\R$, $a,b>0$, $\mu$ and $\nu$ are finite nonnegative
measures, and $\supp\nu\subset K$.
Then
\begin{align}
 U(s)\leq\max\left\{1,\frac{a}{b}\right\}V(s)
 \qquad(0\leq s\leq A).\label{eq:mass}
\end{align}
In particular, if $a\leq b$, then
\begin{align}
 \|f\|_2^2\leq\|g\|_2^2.\label{eq:l2}
\end{align}
\end{proposition}

\begin{proof}
We first claim that
\begin{align*}
 k:=\sup_{0<s\leq A}\frac{U(s)}{V(s)}<\infty.
\end{align*}
To this end, let $s_1\in(0,|G|)$.
By Lemma \ref{lem:short}, we find that $f,g\in L^\infty(S)$.
In addition, using \eqref{eq:duhamel}, the nonnegativity of $P_tg$, and
\eqref{eq:local} with $L=\overline{C_{s_1}}\subset G$, we find that,
for almost every $x\in C_{s_1}$,
\begin{align*}
 g(x)&=e^{\al t}P_tg(x)+b\beta_t-\mathcal R_t\nu(x)
 \geq b\beta_t-Ct^2.
\end{align*}
Since $\lim_{t\downarrow0}\frac{\beta_t}{t}=1$ and $b>0$, it follows
that $b\beta_t-Ct^2\geq c>0$ for some fixed sufficiently small $t$.
Then, by the definitions of $U$ and $V$, we find that
\begin{align*}
 V(s)\geq c\min\{s,s_1\}\quad\text{and}\quad
 \frac{U(s)}{V(s)}
 \leq\frac{\|f\|_\infty s}{c\min\{s,s_1\}}
 \leq\frac{A\|f\|_\infty}{cs_1}
 \qquad(0<s\leq A).
\end{align*}
This finishes the proof of the above claim.

Next, we show \eqref{eq:mass}.
Assume that $k>\max\{1,\frac{a}{b}\}$.
Since $V$ is continuous and $V(|G|)=1$, it follows that there exists
$s_0\in(0,|G|)$ such that $V(s_0)>\frac{1}{k}$.
By the normalization of $f$ and the monotonicity of $V$, we conclude
that, for any $s\in[s_0,A]$,
\begin{align}
 \frac{U(s)}{V(s)}\leq\frac{1}{V(s_0)}<k.\label{eq:large}
\end{align}
Now, we estimate $U(s)$ for $0<s\leq s_0$.
Notice that $\overline{C_s}\subset\overline{C_{s_0}}\subset G$.
Using \eqref{eq:duhamel} for $f$, $\mathcal R_t\mu\geq0$, Lemma
\ref{lem:rearr}, \eqref{eq:duhamel} for $g$, and \eqref{eq:local} with
$L=\overline{C_{s_0}}$, we find that, for any $0<t\leq1$,
\begin{align}
 U(s)&\leq e^{\al t}\sup_{|E|=s}\int_E P_tf\ds+a\beta_t s\notag\\
 &\leq ke^{\al t}\int_{C_s}P_tg\ds+a\beta_t s\notag\\
 &=kV(s)-(kb-a)\beta_t s+k\int_{C_s}\mathcal R_t\nu\ds\notag\\
 &\leq kV(s)-(kb-a)\beta_t s+Ckt^2s,\label{eq:gain}
\end{align}
where $C$ is independent of $s$ and $t$.
Since $kb-a>0$ and $\frac{\beta_t}{t}\to1$ as $t\downarrow0$, it
follows that there exists $t\in(0,1]$ such that
$\delta:=(kb-a)\beta_t-Ckt^2>0$.
Then, by \eqref{eq:gain}, $V(s)\leq\|g\|_\infty s$, and
\eqref{eq:large}, we conclude that
\begin{align*}
 k&=\max\left\{\sup_{0<s\leq s_0}\frac{U(s)}{V(s)},
 \sup_{s_0\leq s\leq A}\frac{U(s)}{V(s)}\right\}\\
 &\leq\max\left\{\sup_{0<s\leq s_0}
 \left[k-\delta\frac{s}{V(s)}\right],\frac{1}{V(s_0)}\right\}\\
 &\leq\max\left\{k-\frac{\delta}{\|g\|_\infty},\frac{1}{V(s_0)}\right\}<k.
\end{align*}
Thus, \eqref{eq:mass} holds even if the supremum is approached only as
$s\downarrow0$.

Finally, we prove \eqref{eq:l2}.
To this end, assume that $a\leq b$.
Using the definition of $U$ with $E=\{f>\tau\}$, \eqref{eq:mass}, and
the definition of $V$, we conclude that, for any $\tau\geq0$,
\begin{align*}
 \int_S(f-\tau)_+\ds
 &=\sup_{0\leq s\leq A}\{U(s)-\tau s\}\\
 &\leq\sup_{0\leq s\leq A}\{V(s)-\tau s\}
 \leq\int_S(g-\tau)_+\ds.
\end{align*}
Then, by Tonelli's theorem and $2\int_0^\infty(z-\tau)_+\dd\tau=z^2$
for $z\geq0$, we find that
\begin{align*}
 \|f\|_2^2
 &=2\int_0^\infty\int_S(f-\tau)_+\ds\dd\tau
 \leq2\int_0^\infty\int_S(g-\tau)_+\ds\dd\tau
 =\|g\|_2^2.
\end{align*}
This completes the proof of Proposition \ref{prop:mass}.
\end{proof}

Now, we show Theorem \ref{thm:comparison}.

\begin{proof}[Proof of Theorem \ref{thm:comparison}]
If $T(V_F)=\{0\}$, then, by \eqref{eq:lambda}, we have $\la_F=\infty$
and hence \eqref{eq:maincomp}.
Without loss of generality, we may assume that $T(V_F)\ne\{0\}$.
Let
\begin{align*}
 J:=\left[-\frac{m}{2},\min\{\la_F,\la_K\}\right)\quad\text{and}\quad
 h(\al):=Y_F(\al)-Y_K(\al)\qquad(\al\in J).
\end{align*}
By Proposition \ref{prop:start}, we conclude that $h(-\frac{m}{2})\geq0$.
For any $\al\in J$ with $h(\al)\leq0$, let $f$ and $g$ be the traces of
the minimizers in \eqref{eq:Y} corresponding to $F$ and $K$,
respectively.
By \eqref{eq:euler} and Lemma \ref{lem:defect}, we find that all the
assumptions of Proposition \ref{prop:mass} are satisfied with
$a=Y_F(\al)\leq Y_K(\al)=b$.
Then, using \eqref{eq:Yder} and \eqref{eq:l2}, we conclude that
\begin{align*}
 h'(\al)=Y_F'(\al)-Y_K'(\al)
 =-\|f\|_2^2+\|g\|_2^2\geq0
 \qquad\text{whenever }h(\al)\leq0.
\end{align*}
Let $h_-:=\max\{-h,0\}$.
From the above estimate and $h_-(-\frac{m}{2})=0$, we deduce that, for
any $\al\in J$,
\begin{align*}
 0\leq[h_-(\al)]^2
 &=-2\int_{-\frac{m}{2}}^\al h_-(\beta)h'(\beta)\dd\beta\leq0.
\end{align*}
Then we have
\begin{align}
 Y_F(\al)\geq Y_K(\al)\qquad(\al\in J).\label{eq:order}
\end{align}
If $\la_F<\la_K$, then, by \eqref{eq:Yder}, \eqref{eq:order}, and Lemma
\ref{lem:Y}, we have
\begin{align*}
 0=\lim_{\al\uparrow\la_F}Y_F(\al)
 \geq\lim_{\al\uparrow\la_F}Y_K(\al)
 =Y_K(\la_F)>0.
\end{align*}
Thus, $\la_F\geq\la_K=\la_\tht$.
Moreover, by Lemma \ref{lem:capformula} below, we find that the
capacities of $K_\tht$, $\tht\in(0,\pi)$, run through $(0,mA)$.
This completes the proof of Theorem \ref{thm:comparison}.
\end{proof}

\section{Sharp Capacitary Trace Inequality on the Unit Ball}\label{sec:endpoints}

In this section, as an application of Theorem \ref{thm:comparison}, we
characterize the best constant $c_n^*$ in \eqref{eq:problem}.
To present this result, we need the following concept.
The \emph{regularized incomplete beta function} is defined by setting
\begin{align*}
 I_z(a,b):=\frac{\int_0^z t^{a-1}(1-t)^{b-1}\dd t}
 {\int_0^1 t^{a-1}(1-t)^{b-1}\dd t}
 \qquad(a,b>0,\ 0\leq z\leq1).
\end{align*}
For any $\tht\in(0,\pi)$, let
\begin{align}
 q_\tht:=I_{\sin^2(\frac{\tht}{2})}
 \left(\frac{n-2}{2},\frac{n}{2}\right)\quad\text{and}\quad
 R(\tht):=\frac{m q_\tht}{\la_\tht}.\label{eq:q}
\end{align}
Our second main result is the following sharp capacitary trace inequality.

\begin{theorem}\label{thm:sharp}
Let $c_n^*$ be the best constant in \eqref{eq:problem} and let $R$ be
as in \eqref{eq:q}.
Then the following assertions hold.

\textup{(i)} For any $n\geq3$, we have
\begin{align}
 c_n^*=A\max_{0<\tht<\pi} R(\tht).\label{eq:best}
\end{align}
Moreover,
\begin{align}
 2A<c_n^*<nA.\label{eq:strict}
\end{align}

\textup{(ii)} $R$ is continuous on $(0,\pi)$ and satisfies
\begin{align*}
 \lim_{\tht\downarrow0}R(\tht)=2\quad\text{and}\quad
 \lim_{\tht\uparrow\pi}R(\tht)=0.
\end{align*}
Moreover, for any sufficiently small $\tht>0$, $R(\tht)>2$.
\end{theorem}

\begin{remark}
\textup{(i)} By Theorem \ref{thm:comparison} and Lemma
\ref{lem:capformula} below, we reduce the supremum over all closed sets
in \eqref{eq:sup} to a supremum over a single angle.
A key point in the proof of Theorem \ref{thm:sharp} is the strict
inequality $R(\tht)>2$ for all sufficiently small $\tht$.
From this and Theorem \ref{thm:sharp}\textup{(ii)}, we deduce that the
maximum in \eqref{eq:best} is attained at a nondegenerate cap.
We should point out that the attainment in \eqref{eq:best} concerns the
choice of the zero set and the passage to $\Lip(\Bbar)$ is by
approximation.

\textup{(ii)} If $n=3$, then, by \eqref{eq:q} and \eqref{eq:best}, we have
\begin{align*}
 q_\tht=\frac{\tht+\sin\tht}{\pi}\quad\text{and}\quad
 c_3^*=4\max_{0<\tht<\pi}\frac{\tht+\sin\tht}{\la_\tht}.
\end{align*}
It is also interesting to know whether the maximizing angle in
\eqref{eq:best} is unique.
\end{remark}

\subsection{Wiener capacity of a spherical cap}

In this subsection, we compute the Wiener capacity of $K_\tht$ via the
minimizer in \eqref{eq:Y} at $\al_0=-\frac{m}{2}$.
In what follows, let $K:=K_\tht$ and $q:=\frac{\capa(K)}{mA}$.
To this end, we first represent the trace of a multiple of the
minimizer in terms of a Riesz potential.

\begin{lemma}\label{lem:potential}
There exist a nonnegative measure $\eta_\tht$ supported on $K$ and a
function $P\in H^{\frac{1}{2}}(S)$ such that
\begin{align}
 \eta_\tht(S)=q\quad\text{and}\quad
 P(x)=\int_K|x-y|^{-m}\dd\eta_\tht(y)
 \quad\text{for almost every }x\in S.\label{eq:potential}
\end{align}
Moreover, $\har(1-P)\in V_K$, $P=1$ almost everywhere on $K$, and
\begin{align}
 \av{P}=q\quad\text{and}\quad
 2\inner{\Lambda P}{P}+m\|P\|_2^2=mAq.\label{eq:potentialenergy}
\end{align}
\end{lemma}

\begin{proof}
Let $u_0$ be the minimizer in \eqref{eq:Y} for $K$ at $\al_0$ and let
$y_0:=Y_K(\al_0)$.
Moreover, let
\begin{align*}
 \gamma:=\frac{m}{2y_0},\quad w:=\gamma u_0,\quad\text{and}\quad P:=1-Tw.
\end{align*}
By $H^1_0(B)\subset V_K$ and \eqref{eq:euler}, we find that $w$ is
harmonic in $B$ and hence $w=\har(1-P)\in V_K$.
This implies that $Tw=0$ almost everywhere on $K$ and hence $P=1$
almost everywhere on $K$.
Using Proposition \ref{prop:start}, the definition of $\gamma$, and
\eqref{eq:Y}, we find that
\begin{align*}
 \gamma=\frac{m}{2Y_K(\al_0)}
 =A-\frac{\capa(K)}{m}=A(1-q)\quad\text{and}\quad
 \av{P}=1-\frac{\gamma}{A}\int_S Tu_0\ds=q.
\end{align*}
Moreover, by the harmonicity of $w$, \eqref{eq:Y}, and the equality in
\eqref{eq:start}, we conclude that
\begin{align*}
 2\inner{\Lambda P}{P}+m\|P\|_2^2
 &=2\en(w)+m\|1-Tw\|_2^2\\
 &=2\gamma^2y_0-2m\gamma+mA\\
 &=mA-\frac{m^2}{2y_0}=\capa(K)=mAq.
\end{align*}
This implies \eqref{eq:potentialenergy}.

Next, we show \eqref{eq:potential}.
To this end, let $\nu$ be the measure in Lemma \ref{lem:defect}
corresponding to $u_0$ and let $\eta_\tht:=\frac{2\gamma}{mA}\nu$.
By the definition of $P$, \eqref{eq:defect}, and $2\gamma y_0=m$, we find that
\begin{align*}
 (2\Lambda+m)P
 &=m-\gamma(2\Lambda+m)Tu_0\\
 &=m-2\gamma(y_0-\nu)=2\gamma\nu=mA\eta_\tht.
\end{align*}
From this and \eqref{eq:potentialenergy}, we deduce that
$\eta_\tht(S)=q$ by testing against the constant function $1$.
Notice that the multiplier of $(2\Lambda+m)^{-1}$ on the spherical
harmonics of degree $k$ is
\begin{align*}
 \frac{1}{2k+m}=\frac{1}{2}\int_0^\infty e^{-\frac{mt}{2}}e^{-kt}\dd t.
\end{align*}
Using \eqref{eq:poisson}, the change of variables $r=e^{-t}$, and
$m=n-2$, we conclude that, for any $x,y\in S$ with $x\ne y$,
\begin{align}
 \frac{1}{2}\int_0^\infty e^{-\frac{mt}{2}}p_t(x,y)\dd t
 &=\frac{1}{2A}\int_0^1
 \frac{r^{\frac{m}{2}-1}(1-r^2)}{|x-ry|^n}\dd r\notag\\
 &=\frac{1}{mA}\int_0^1\frac{d}{dr}
 \left(\frac{r^{\frac{m}{2}}}{|x-ry|^m}\right)\dd r
 =\frac{|x-y|^{-m}}{mA}.\label{eq:inverse}
\end{align}
Since the integral of this kernel in $x$ is $\frac{1}{m}$, we have the
same representation for the inverse acting on a finite measure by
testing against smooth functions.
Then, by \eqref{eq:inverse} and $\supp\eta_\tht\subset K$, we find that
\eqref{eq:potential} holds.
This completes the proof of Lemma \ref{lem:potential}.
\end{proof}

Now, we present the main result of this subsection.

\begin{lemma}\label{lem:capformula}
For any $\tht\in(0,\pi)$,
\begin{align}
 \frac{\capa(K_\tht)}{mA}
 =I_{\sin^2(\frac{\tht}{2})}\left(\frac{m}{2},\frac{n}{2}\right)=q_\tht.\label{eq:capformula}
\end{align}
In particular, $\capa(K_\tht)$ is continuous and strictly increasing
from zero to $mA$ as $\tht$ increases from zero to $\pi$.
\end{lemma}

\begin{remark}
Observe that \eqref{eq:capformula} also follows from the formula for
the mass of the balayage of the uniform probability measure in
Brauchart, Dragnev, and Saff \cite[Lemma 30]{BDS} with sphere
dimension $n-1$, Riesz exponent $n-2$, and cap parameter $-\cos\tht$.
To prove \eqref{eq:capformula} with the normalization in
\eqref{eq:cap}, we use Lemma \ref{lem:potential}.
\end{remark}

\begin{proof}[Proof of Lemma \ref{lem:capformula}]
In what follows, we use $U^\rho$ to denote the potential of a measure
$\rho$ for the kernel $|x-y|^{-m}$ on $S$ or on $\R^{n-1}$.
To prove \eqref{eq:capformula}, it suffices to construct a positive
measure $\rho$ supported on $K$, absolutely continuous with respect to
$\sigma$, with $U^\rho=1$ everywhere on $K$, and compute its mass.
Indeed, by Lemma \ref{lem:potential}, the absolute continuity of
$\rho$, and Tonelli's theorem, we conclude that
\begin{align}
 q&=\eta_\tht(S)=\int_K U^\rho\dd\eta_\tht\notag\\
 &=\int_K\int_K|x-y|^{-m}\dd\eta_\tht(y)\dd\rho(x)
 =\int_K P\dd\rho=\rho(S)=\int_K U^\rho\dd\rho.\label{eq:reciprocity}
\end{align}

Let $d:=n-1$ and let $X\colon\R^d\to S\setminus\{-\xi\}$ denote the
inverse stereographic projection with $X(0)=\xi$.
Moreover, let $L:=\tan(\frac{\tht}{2})$ and $p(x):=\frac{2}{1+|x|^2}$.
Notice that $X$ maps the closed disk $\{x\in\R^d:|x|\leq L\}$ onto $K$ and
\begin{align*}
 |X(x)-X(z)|=\sqrt{p(x)p(z)}\,|x-z|\quad\text{and}\quad
 \dd\sigma(X(x))=p(x)^d\dx.
\end{align*}
For any measure $\rho$ on $S$ with $\rho(\{-\xi\})=0$, let
$\dd\widetilde\rho(x):=p(x)^{-\frac{m}{2}}\dd\rho(X(x))$.
Then, by the above identities and the definition of $U^\rho$, we find that
\begin{align*}
 U^{\widetilde\rho}(x)
 =\int_{\R^d}\frac{p(z)^{-\frac{m}{2}}}{|x-z|^m}\dd\rho(X(z))
 =p(x)^{\frac{m}{2}}U^\rho(X(x))
\end{align*}
and
\begin{align*}
 \int_{\R^d}U^{\widetilde\rho}\dd\widetilde\rho
 =\int_{\R^d}U^\rho(X(x))\dd\rho(X(x))
 =\int_S U^\rho\dd\rho.
\end{align*}
In particular, by \eqref{eq:inverse}, the potential of the uniform
probability measure on $S$ is one on $S$ and its transform $\tau$
satisfies
\begin{align*}
 \dd\tau(x)=\frac{1}{A}p(x)^{\frac{n}{2}}\dx,\quad
 U^\tau(x)=p(x)^{\frac{m}{2}},\quad\text{and}\quad
 \int_{\R^d}U^\tau\dd\tau=1.
\end{align*}

Next, we construct a measure supported on the closed disk of radius $L$
with the same potential as $\tau$ on this disk.
For any $s>0$, let
\begin{align*}
 \dd e_s(x):=\begin{cases}
 \displaystyle\frac{2}{\pi|\mathbb S^{d-1}|}
 \frac{\dx}{\sqrt{s^2-|x|^2}},&|x|<s,\\
 0,&|x|\geq s
 \end{cases}.
\end{align*}
We claim that $U^{e_s}(x)=1$ for any $|x|\leq s$.
Indeed, since $m=d-1$, it follows that the radial Jacobian in polar
coordinates centered at $x$ cancels the factor $|x-y|^{-m}$.
Let $a$ denote half the length of the chord through $x$ in the
direction $\omega\in\mathbb S^{d-1}$.
Using the pairing of opposite rays and translation to the midpoint of
the chord, we find that
\begin{align*}
 U^{e_s}(x)
 &=\frac{1}{\pi|\mathbb S^{d-1}|}
 \int_{\mathbb S^{d-1}}\int_{-a}^a
 \frac{\dd v}{\sqrt{a^2-v^2}}\dd\sigma(\omega)
 =\frac{1}{\pi|\mathbb S^{d-1}|}
 \int_{\mathbb S^{d-1}}\pi\dd\sigma(\omega)=1.
\end{align*}
In particular, if $|x|=s$, then the tangent directions form a set of
surface measure zero.
By scaling, the above claim, and the symmetry of the kernel, we find that
\begin{align*}
 e_s(\R^d)=C_d s^m\quad\text{and}\quad
 \int_{\R^d}U^{e_s}\dd e_t
 =\int_{\R^d}U^{e_{\max\{s,t\}}}\dd e_{\min\{s,t\}}
 =C_d\min\{s,t\}^m.
\end{align*}

Now, we claim that there exists a constant $c>0$ such that
\begin{align*}
 \tau=\int_0^\infty e_s w(s)\dd s\quad\text{and}\quad
 w(s):=cs(1+s^2)^{-\frac{n+1}{2}}.
\end{align*}
Indeed, by the change of variables $z=\frac{s^2-r^2}{1+r^2}$ with
$r=|x|$, we find that
\begin{align*}
 &\int_r^\infty\frac{s(1+s^2)^{-\frac{n+1}{2}}}{\sqrt{s^2-r^2}}\dd s\\
 &\quad=\frac{(1+r^2)^{-\frac{n}{2}}}{2}
 \int_0^\infty z^{-\frac{1}{2}}(1+z)^{-\frac{n+1}{2}}\dd z.
\end{align*}
From this and the expressions for $\dd e_s$ and $\dd\tau$, we deduce
that the above claim holds.
Let $\widetilde\rho:=\int_0^\infty e_{\min\{s,L\}}w(s)\dd s$.
By the first claim and the definition of $\tau$, we find that, for any
$|x|\leq L$,
\begin{align*}
 U^{\widetilde\rho}(x)
 &=\int_0^\infty U^{e_{\min\{s,L\}}}(x)w(s)\dd s\\
 &=\int_0^\infty U^{e_s}(x)w(s)\dd s
 =U^\tau(x)=p(x)^{\frac{m}{2}}.
\end{align*}
Since $\widetilde\rho$ is absolutely continuous and supported on the
closed disk of radius $L$, it follows that its inverse transform $\rho$
has all the required properties.

Finally, using \eqref{eq:reciprocity}, the invariance of the energy,
the formula for $\int_{\R^d}U^{e_s}\dd e_t$, and Tonelli's theorem, we
obtain
\begin{align*}
 q&=\int_{\R^d}U^{\widetilde\rho}\dd\widetilde\rho\\
 &=C_d\int_0^\infty\int_0^\infty
 \min\{s,t,L\}^m w(s)w(t)\dd s\dd t\\
 &=C_d\int_0^L mr^{m-1}
 \left[\int_r^\infty w(s)\dd s\right]^2\dd r.
\end{align*}
In particular, if $L=\infty$, then the last expression equals the
energy of $\tau$, namely one.
By the definition of $w$, we find that
\begin{align*}
 \int_r^\infty w(s)\dd s
 &=c\int_r^\infty s(1+s^2)^{-\frac{n+1}{2}}\dd s
 =\frac{c}{n-1}(1+r^2)^{-\frac{n-1}{2}}.
\end{align*}
Using this, the ratio of the two energies, and the change of variables
$z=\frac{r^2}{1+r^2}$, we conclude that
\begin{align*}
 q&=\frac{\int_0^L r^{m-1}(1+r^2)^{-(n-1)}\dd r}
 {\int_0^\infty r^{m-1}(1+r^2)^{-(n-1)}\dd r}\\
 &=\frac{\int_0^{\sin^2(\frac{\tht}{2})}
 z^{\frac{m}{2}-1}(1-z)^{\frac{n}{2}-1}\dd z}
 {\int_0^1 z^{\frac{m}{2}-1}(1-z)^{\frac{n}{2}-1}\dd z}
 =I_{\sin^2(\frac{\tht}{2})}\left(\frac{m}{2},\frac{n}{2}\right).
\end{align*}
From this and the positivity of the integrand on $(0,1)$, we deduce
that $\capa(K_\tht)$ increases continuously and strictly from zero to
$mA$.
This completes the proof of Lemma \ref{lem:capformula}.
\end{proof}

\subsection{Estimates of $R$ and proof of Theorem \ref{thm:sharp}}

In this subsection, we first estimate $R(\tht)$ as $\tht\downarrow0$
and then prove Theorem \ref{thm:sharp}.
The following proposition plays a key role in the proof of Theorem \ref{thm:sharp}.

\begin{proposition}\label{prop:small}
Let $R$ be the same as in \eqref{eq:q}.
Then $\lim_{\tht\downarrow0}R(\tht)=2$ and $R(\tht)>2$ for any
sufficiently small $\tht>0$.
\end{proposition}

\begin{proof}
Let $P$ and $\eta_\tht$ be the same as in Lemma \ref{lem:potential}.
Moreover, let $q:=q_\tht$, $\la:=\la_\tht$, and $b:=\frac{1}{A}\|P\|_2^2$.
We first show that $R(\tht)>2$ for any sufficiently small $\tht>0$.
Indeed, by the Cauchy--Schwarz inequality, \eqref{eq:potentialenergy},
and \eqref{eq:spectrum}, we find that
\begin{align*}
 q^2=\left(\av{P}\right)^2
 \leq\frac{1}{A}\|P\|_2^2=b
 =q-\frac{2}{mA}\inner{\Lambda P}{P}<q.
\end{align*}
Indeed, since $P=1$ almost everywhere on $K$ and $\av{P}=q<1$, it
follows that $P$ cannot be constant.
Using $\har(1-P)\in V_K$ in \eqref{eq:lambda},
\eqref{eq:potentialenergy}, and \eqref{eq:q}, we find that
\begin{align*}
 \la\leq\frac{\inner{\Lambda P}{P}}{\|1-P\|_2^2}
 =\frac{m(q-b)}{2(1-2q+b)}
\end{align*}
and
\begin{align}
 R(\tht)=\frac{mq}{\la}
 \geq\frac{2q(1-2q+b)}{q-b}
 =2+\frac{2[(1+q)b-2q^2]}{q-b}.\label{eq:trial}
\end{align}
From this and Lemma \ref{lem:capformula}, we deduce that $\la\to0$ as
$\tht\downarrow0$.
Notice that $\frac{\eta_\tht}{q}$ is a probability measure supported on $K_\tht$.
By \eqref{eq:potential}, we find that, for any $x\in
S\setminus\{\xi\}$, the integral representative of $P$ satisfies
\begin{align*}
 \frac{P(x)}{q}
 =\int_{K_\tht}|x-y|^{-m}\frac{\dd\eta_\tht(y)}{q}
 \longrightarrow |x-\xi|^{-m}\qquad(\tht\downarrow0).
\end{align*}
Then, using Fatou's lemma and $2m\geq n-1$, we conclude that
\begin{align}
 \liminf_{\tht\downarrow0}\frac{b}{q^2}
 &\geq\frac{1}{A}\int_S\liminf_{\tht\downarrow0}
 \left[\frac{P(x)}{q}\right]^2\dd\sigma(x)\notag\\
 &=\frac{1}{A}\int_S|x-\xi|^{-2m}\dd\sigma(x)=\infty.\label{eq:fatou}
\end{align}
In particular, if $n=3$, then the last integral diverges logarithmically.
Combining \eqref{eq:fatou} and \eqref{eq:trial}, we conclude that
$R(\tht)>2$ for any sufficiently small $\tht>0$.

Now, we prove that $\limsup_{\tht\downarrow0}R(\tht)\leq2$.
To this end, let $u\in V_K$ be a nonnegative first eigenfunction and
let $f:=Tu$ with $\|f\|_2^2=A$.
Since $H^1_0(B)\subset V_K$, we have $u=\har f$.
By the first variation in \eqref{eq:lambda}, Lemma \ref{lem:defect}
with $a=0$, and the Cauchy--Schwarz inequality, we find that
\begin{align*}
 \Lambda f=\la f-\mu,\quad
 \mu\geq0,\quad\text{and}\quad \mu(S)=\la\int_S f\ds\leq A\la.
\end{align*}
We claim that
\begin{align}
 1-\overline f^{\,2}=o(\la)\qquad(\tht\downarrow0).\label{eq:variance}
\end{align}
Notice that \eqref{eq:spectrum} alone implies only $1-\overline f^{\,2}\leq\la$.
To this end, let $Y$ be a fixed real-valued spherical harmonic of
degree $k\geq1$ with $\|Y\|_2=1$.
Then, by the equation for $f$ and $\Lambda Y=kY$, we conclude that
\begin{align*}
 |k-\la|\left|\int_S fY\ds\right|
 =\left|\int_S Y\dd\mu\right|
 \leq\mu(S)\|Y\|_\infty\leq A\la\|Y\|_\infty.
\end{align*}
From this and $\la\to0$, we deduce that, for any fixed positive integer
$N$, $\sum_{k=1}^N\|f_k\|_2^2=O_N(\la^2)$.
Using the above estimate, \eqref{eq:spectrum}, and $\inner{\Lambda
f}{f}=A\la$, we find that
\begin{align*}
 0\leq\frac{1-\overline f^{\,2}}{\la}
 &=\frac{1}{A\la}\left[\sum_{k=1}^N\|f_k\|_2^2
 +\sum_{k>N}\|f_k\|_2^2\right]\\
 &\leq O_N(\la)+\frac{1}{A\la(N+1)}
 \sum_{k>N}k\|f_k\|_2^2
 \leq O_N(\la)+\frac{1}{N+1}.
\end{align*}
Letting $\tht\downarrow0$ and $N\to\infty$ by turns in the above
estimate, we obtain \eqref{eq:variance}.
From the first inequality in \eqref{eq:bound}, \eqref{eq:capformula},
and \eqref{eq:variance}, we deduce that
\begin{align*}
 \limsup_{\tht\downarrow0}R(\tht)
 &=\limsup_{\tht\downarrow0}\frac{\capa(K)}{A\la}\\
 &\leq\lim_{\tht\downarrow0}\frac{m}{2\la+m}
 \left(2+m\frac{1-\overline f^{\,2}}{\la}\right)=2.
\end{align*}
This completes the proof of Proposition \ref{prop:small}.
\end{proof}

Now, we prove Theorem \ref{thm:sharp}.

\begin{proof}[Proof of Theorem \ref{thm:sharp}]
We first show that $\frac{c_n^*}{A}=\sup_{0<\tht<\pi}R(\tht)$.
By Lemma \ref{lem:capformula}, we find that, for any closed
$F\subset\Bbar$ with $0<\capa(F)<mA$, there exists a unique
$\tht\in(0,\pi)$ such that $\capa(F)=\capa(K_\tht)$.
Then, by Theorem \ref{thm:comparison} and \eqref{eq:capformula}, we find that
\begin{align*}
 \frac{\capa(F)}{\la_F}\leq
 \frac{\capa(K_\tht)}{\la_\tht}
 =A\frac{m q_\tht}{\la_\tht}=A R(\tht).
\end{align*}
If $\capa(F)=mA$, then, by Lemma \ref{lem:bound}, we have $T(V_F)=\{0\}$.
From this, \eqref{eq:sup}, and the admissibility of all the caps, we deduce that
\begin{align*}
 \frac{c_n^*}{A}
 \leq\sup_{0<\tht<\pi}R(\tht)
 =\frac{1}{A}\sup_{0<\tht<\pi}\frac{\capa(K_\tht)}{\la_\tht}
 \leq\frac{c_n^*}{A}.
\end{align*}

Next, we show that $R$ is continuous on $(0,\pi)$.
Fix $\tht_0\in(0,\pi)$.
Let $\varphi$ denote the polar angle measured from $\xi$.
Choose a smooth cutoff $\chi$ supported in $(0,\pi)$ such that $\chi(\tht_0)=1$.
Moreover, let $\zeta$ be a smooth radial cutoff vanishing near the
origin and equal to one near $r=1$.
Observe that, for any sufficiently small $|h|$, the map
\begin{align*}
 (r,\varphi,\omega)\longmapsto(r,\varphi+h\zeta(r)\chi(\varphi),\omega)
\end{align*}
is a smooth diffeomorphism of $\Bbar$ mapping $K_{\tht_0}$ onto $K_{\tht_0+h}$.
Moreover, by the smoothness of $\chi$ and $\zeta$, we find that the map
and its inverse both converge to the identity in $C^1(\Bbar)$ as
$h\to0$.
By the changes of variables in $B$ and on $S$, we find that the
Rayleigh quotient of any admissible Lipschitz function changes by a
factor $1+O(|h|)$ uniformly in the function.
Then, using this estimate in both directions and \eqref{eq:lambda}, we conclude that
\begin{align*}
 (1-C|h|)\la_{\tht_0}
 \leq\la_{\tht_0+h}\leq(1+C|h|)\la_{\tht_0}.
\end{align*}
From this and \eqref{eq:q}, we deduce that $R$ is continuous at $\tht_0$.

Now, we claim that $\la_\tht\to\infty$ as $\tht\uparrow\pi$.
Otherwise, there exists a sequence of first eigenfunctions with unit
trace norms corresponding to angles tending to $\pi$ such that their
energies are bounded.
By \eqref{eq:tracecontrol} and the compactness of $T$, we find that a
subsequence of the traces converges strongly in $L^2(S)$ to a function
of norm one.
However, the limit vanishes almost everywhere on $S$ since the traces
vanish outside $G_\tht$ and $|G_\tht|\to0$, which is a contradiction.
From this and \eqref{eq:q}, we deduce that $\lim_{\tht\uparrow\pi}R(\tht)=0$.
By this and Proposition \ref{prop:small}, we conclude that \textup{(ii)} holds.

Finally, we prove \textup{(i)}.
Indeed, by \textup{(ii)} and the continuity of $R$ on $[0,\pi]$ after
extension to the endpoints, we find that there exists
$\tht_*\in(0,\pi)$ such that
\begin{align*}
 2<R(\tht_*)=\max_{0<\tht<\pi}R(\tht)=\frac{c_n^*}{A}.
\end{align*}
Moreover, by \eqref{eq:capformula} and \eqref{eq:bound} applied to a
first eigenfunction at $\tht_*$, we conclude that
\begin{align*}
 \frac{c_n^*}{A}
 =\frac{\capa(K_{\tht_*})}{A\la_{\tht_*}}
 \leq\frac{mn}{2\la_{\tht_*}+m}<n.
\end{align*}
This implies \eqref{eq:best} and \eqref{eq:strict}.
By approximation of this eigenfunction in $H^1(B)$ by Lipschitz
functions vanishing on $K_{\tht_*}$, we find that no smaller constant
is admissible in \eqref{eq:problem}.
This completes the proof of Theorem \ref{thm:sharp}.
\end{proof}

\subsection{An integral formula for the best constant}\label{sec:formula}

In this subsection, we characterize $c_n^*$ in terms of integrals and
finite matrices.
To this end, we first introduce two matrices associated with the closed
cap $K_\tht$.
For any $x\in S$ and integer $j\geq0$, let
\begin{align*}
 z(x):=x\cdot\xi\quad\text{and}\quad
 b_{j,\tht}(x):=[\cos\tht-z(x)]_+\,z(x)^j.
\end{align*}
For any positive integer $N$, let $M_N(\tht)$ and $D_N(\tht)$ be the
$N\times N$ matrices with entries indexed by $0\leq i,j<N$ and defined
by
\begin{align*}
 [M_N(\tht)]_{ij}
 :=\int_S b_{i,\tht}(x)b_{j,\tht}(x)\dd\sigma(x)
\end{align*}
and
\begin{align}
 [D_N(\tht)]_{ij}
 :=\frac{1}{A}\int_S\int_S
 \frac{[b_{i,\tht}(x)-b_{i,\tht}(y)]
 [b_{j,\tht}(x)-b_{j,\tht}(y)]}{|x-y|^n}
 \dd\sigma(x)\dd\sigma(y).\label{eq:matrixD}
\end{align}
Since $b_{j,\tht}\in\Lip(S)$ and $|x-y|^{2-n}$ is locally integrable on
the $(n-1)$-dimensional sphere, it follows that all the entries in
\eqref{eq:matrixD} are finite.
Moreover, by rotational invariance, we find that both matrices are
independent of the choice of $\xi$.
Using Theorem \ref{thm:sharp}, we obtain the following corollary.

\begin{corollary}\label{cor:integral}
Let $q_\tht$ be the same as in \eqref{eq:q}.
Then, for any $\tht\in(0,\pi)$, both $M_N(\tht)$ and $D_N(\tht)$ are
positive definite.
Moreover,
\begin{align}
 \frac{c_n^*}{A}
 =\lim_{N\to\infty}
 \left\{\frac{1}{\pi}\int_0^\pi(m q_\tht)^N
 \operatorname{tr}\left[(D_N(\tht)^{-1}M_N(\tht))^N\right]
 \dd\tht\right\}^{\frac{1}{N}},\label{eq:moment}
\end{align}
where $\operatorname{tr}$ denotes the matrix trace.
\end{corollary}

\begin{proof}
We first show the positive definiteness of $M_N(\tht)$ and $D_N(\tht)$.
Indeed, by \eqref{eq:poisson}, we find that
\begin{align*}
 \frac{p_t(x,y)}{t}\leq C|x-y|^{-n}\quad(0<t\leq1)\quad\text{and}\quad
 \lim_{t\downarrow0}\frac{p_t(x,y)}{2t}
 =\frac{1}{A|x-y|^n}\quad(x\ne y).
\end{align*}
Using the spherical harmonic expansion, the symmetry of $p_t$,
$P_t1=1$, and the Lebesgue dominated convergence theorem, we conclude
that, for any $f\in\Lip(S)$,
\begin{align*}
 \inner{\Lambda f}{f}
 &=\sum_{k=1}^\infty k\|f_k\|_2^2
 =\lim_{t\downarrow0}\sum_{k=1}^\infty
 \frac{1-e^{-kt}}{t}\|f_k\|_2^2\\
 &=\lim_{t\downarrow0}\frac{1}{t}\int_S f(f-P_tf)\ds\\
 &=\lim_{t\downarrow0}\frac{1}{2t}
 \int_S\int_S p_t(x,y)|f(x)-f(y)|^2\dd\sigma(x)\dd\sigma(y)\\
 &=\frac{1}{A}\int_S\int_S
 \frac{|f(x)-f(y)|^2}{|x-y|^n}\dd\sigma(x)\dd\sigma(y).
\end{align*}
From this and polarization, we deduce that $D_N(\tht)$ is the matrix of
the energy form for harmonic extensions.
Notice that $b_{0,\tht},\ldots,b_{N-1,\tht}$ are linearly independent
on $G_\tht$ and the only constant function in their span is zero.
This implies that both matrices are positive definite.

Fix $\tht\in(0,\pi)$.
Let $W_N$ denote the span of $b_{0,\tht},\ldots,b_{N-1,\tht}$.
Moreover, let $\rho_N(\tht)$ be the largest eigenvalue of $D_N(\tht)^{-1}M_N(\tht)$.
Next, we show that
\begin{align*}
 \rho_N(\tht)\uparrow\frac{1}{\la_\tht}
 \qquad(N\to\infty).
\end{align*}
Notice that, for any $f\in\Lip(S)$ vanishing on $K_\tht$, $\har f\in V_{K_\tht}$.
Indeed, by the trace theorem, we find that the difference between $\har
f$ and a Lipschitz extension of $f$ to $\Bbar$ belongs to
$H^1_0(B)\subset V_{K_\tht}$.
Then, by \eqref{eq:matrixD}, the preceding energy identity, and
\eqref{eq:lambda}, we find that
\begin{align}
 \rho_N(\tht)=\max_{0\ne f\in W_N}
 \frac{\|f\|_2^2}{\inner{\Lambda f}{f}}\leq\frac{1}{\la_\tht}.\label{eq:rho}
\end{align}

To prove the desired convergence, it suffices to approximate the trace
of a first eigenfunction in $H^{\frac{1}{2}}(S)$ by elements of
$\bigcup_N W_N$.
To this end, let $u$ be the average of a nonnegative first
eigenfunction over the group of rotations fixing $\xi$ with respect to
normalized Haar measure.
By the linearity and rotational invariance of the weak eigenvalue
equation and the invariance of the positive trace integral, we find
that $u$ is also a first eigenfunction.
Notice that $Tu$ is a \emph{zonal function} depending only on $z$.
Then, using the same averaging procedure for Lipschitz approximations
to $u$ in $V_{K_\tht}$ and the continuity of $T$, we conclude that $Tu$
is a limit in $H^{\frac{1}{2}}(S)$ of zonal Lipschitz functions
vanishing on $K_\tht$.

For any such function $f$ and $\varepsilon>0$, let
\begin{align*}
 f_\varepsilon:=(f-\varepsilon)_+-(-f-\varepsilon)_+.
\end{align*}
Notice that $f_\varepsilon$ vanishes in a neighborhood of $K_\tht$.
Moreover, by the Sobolev chain rule and the Lebesgue dominated
convergence theorem, we find that $f_\varepsilon\to f$ in $H^1(S)$ as
$\varepsilon\downarrow0$.
Since $\frac{f_\varepsilon}{\cos\tht-z}$ on $G_\tht$, extended by zero
on $K_\tht$, is a zonal Lipschitz function on $S$, we find that its
spherical harmonic partial sums converge to it in $H^1(S)$.
Notice that a zonal spherical harmonic of degree $k$ is a polynomial of
degree $k$ in $z$.
From this and the continuity of multiplication by $(\cos\tht-z)_+$ on
$H^1(S)$, we deduce that
\begin{align*}
 f_\varepsilon\in\overline{\bigcup_N W_N}^{\,H^1(S)},\quad
 f\in\overline{\bigcup_N W_N}^{\,H^1(S)},\quad\text{and}\quad
 Tu\in\overline{\bigcup_N W_N}^{\,H^{\frac{1}{2}}(S)}.
\end{align*}
Using \eqref{eq:rho}, $W_N\subset W_{N+1}$, the above approximation,
and the continuity of the energy form, we conclude that
\begin{align*}
 \frac{1}{\la_\tht}
 \geq\lim_{N\to\infty}\rho_N(\tht)
 &=\sup_{0\ne f\in\bigcup_N W_N}
 \frac{\|f\|_2^2}{\inner{\Lambda f}{f}}\\
 &\geq\frac{\|Tu\|_2^2}{\inner{\Lambda Tu}{Tu}}
 =\frac{1}{\la_\tht}.
\end{align*}

Finally, we prove \eqref{eq:moment}.
Notice that $D_N^{-1}M_N$ is similar to the positive definite symmetric
matrix $D_N^{-\frac{1}{2}}M_ND_N^{-\frac{1}{2}}$.
From this and the definition of $\rho_N$, we deduce that
\begin{align*}
 \rho_N^N\leq\operatorname{tr}[(D_N^{-1}M_N)^N]\leq N\rho_N^N.
\end{align*}
Let $L_N$ denote the expression inside the limit in \eqref{eq:moment}.
By the last estimate, the monotonicity of $\rho_N$, \eqref{eq:rho}, and
\eqref{eq:best}, we conclude that, for any fixed positive integer $j$
and $N\geq j$,
\begin{align*}
 \left\{\frac{1}{\pi}\int_0^\pi
 [m q_\tht\rho_j(\tht)]^N\dd\tht\right\}^{\frac{1}{N}}
 &\leq L_N
 \leq N^{\frac{1}{N}}\max_{0<\tht<\pi}R(\tht)
 =N^{\frac{1}{N}}\frac{c_n^*}{A}.
\end{align*}
By the Lebesgue dominated convergence theorem in \eqref{eq:matrixD}, we
find that the entries of both matrices are continuous in $\tht$.
This implies that $m q_\tht\rho_j(\tht)$ is continuous on $(0,\pi)$
and, by \eqref{eq:rho} and \eqref{eq:best}, bounded by
$\frac{c_n^*}{A}$.
Using the convergence of the $L^N((0,\pi),\frac{\dd\tht}{\pi})$ norm to
the supremum for this function, the pointwise convergence of $\rho_j$,
and \eqref{eq:best}, we find that
\begin{align*}
 \frac{c_n^*}{A}
 &\geq\limsup_{N\to\infty}L_N
 \geq\liminf_{N\to\infty}L_N
 \geq\sup_{j\geq1}\sup_{0<\tht<\pi}m q_\tht\rho_j(\tht)\\
 &=\sup_{0<\tht<\pi}m q_\tht\sup_{j\geq1}\rho_j(\tht)
 =\sup_{0<\tht<\pi}\frac{m q_\tht}{\la_\tht}
 =\frac{c_n^*}{A}.
\end{align*}
In particular, no uniform approximation of the eigenvalue near the two
degenerate caps is needed.
This completes the proof of Corollary \ref{cor:integral}.
\end{proof}

{\small\noindent\textbf{Funding}\quad
This project is partially supported by the Natural
Science Foundation of Henan Province (No. 262300421227),
the National Natural Science Foundation of China (Nos. 12301112 and 12501120),
and China Postdoctoral Science Foundation (No. 2025M783094).}

\medskip

\noindent\textbf{Acknowledgements}\quad The authors acknowledge the use of AI tools.
All mathematical arguments and proofs in the final manuscript were independently
verified and finalized by the authors, who take full responsibility for their correctness.

\bigskip

\noindent
Hongchao Jia and Xianjie Yan (Corresponding author)

\smallskip

\noindent School of Mathematics and Statistics, Henan University,
Kaifeng 475004, The People's Republic of China

\smallskip

\noindent {\it E-mails}: \texttt{hongchaojia@henu.edu.cn} (H. Jia)

\noindent\phantom{{\it E-mails:}} \texttt{xianjieyan@henu.edu.cn} (X. Yan)

\end{document}